\documentclass[scale=0.99,noabstractline,authorheader]{stixstacks}

  \newcommand{\bA}{\mathbb A}
  
  \newcommand{\bC}{\mathbb C}

  \newcommand{\bG}{\mathbb G}

  \newcommand{\bN}{\mathbb N}

  \newcommand{\bZ}{\mathbb Z}

  \newcommand{\cO}{\mathcal O}

  \newcommand{\cX}{\mathcal X}
  \newcommand{\cY}{\mathcal Y}
  \newcommand{\cZ}{\mathcal Z}

  \newcommand{\cs}{\mathcal s}

  \newcommand{\rZ}{\mathrm{Z}}

  \renewcommand{\phi}{\varphi}
  \renewcommand{\epsilon}{{\varepsilon}}

\newcommand{\git}{\mathbin{
  \mathchoice{/\mkern-6mu/}% \displaystyle
  {/\mkern-6mu/}% \textstyle
  {/\mkern-5mu/}% \scriptstyle
  {/\mkern-5mu/}}}% \scriptscriptstyle %%GIT quotient
  \DeclareMathOperator{\Spec}{Spec}



  \newcommand{\Gm}{{\mathbb{G}_{\mathrm{m}}}}

  \newcommand{\Map}{\mathrm{Map}}
  \newcommand{\Hom}{\mathrm{Hom}}

\newcommand{\gr}{\mathrm{gr}} %associated graded (a morphism, like \ev and \tot: no operator spacing)
\newcommand{\tot}{\mathrm{tot}} %total point
\newcommand{\ev}{\mathrm{ev}}
\newcommand{\Grad}{\mathrm{Grad}} %Grad
\newcommand{\Filt}{\mathrm{Filt}} %Filt

\newcommand{\BGm}{\mathrm{B}\Gm}

\title{Finiteness of good moduli spaces of graded points}
\author{Andrés Ibáñez Núñez}
\date{December 2026\footnote{A version of this note appeared on the author's website in March 2025.}}

\begin{document}

\maketitle
\thispagestyle{empty}

\begin{abstract}
    We give a brief, conceptual proof that, given a quasi-compact
algebraic stack $\cX$ with good moduli space $X$, the good moduli space of every quasi-compact connected component of $\Grad(\cX)$ is finite over $X$.
Our main intermediate result states that if a stack $\cY$ is a $\Theta$-action retract onto a stack $\cZ$
with good moduli space $Z$, then $Z$ is a categorical moduli space for $\cY$.
\end{abstract}

\printfirstpagenotes

% \clearpage

% \tableofcontents

% \clearpage

\begin{para}[Setup]
Let $\cX$ be an algebraic stack, finitely presented over a noetherian algebraic space $S$, with affine stabilizers and separated diagonal. 
Suppose that $\cX$ has a good moduli space $\pi\colon \cX\to X$ in the sense of \textcite{_Alper_GoodmodulispacesforArtinstacks}.
The \emph{stack of graded points of $\cX$} is the mapping stack $\Grad(\cX)\coloneq\mathrm{Map}(\BGm, \cX)$, which is also algebraic, locally finitely presented, and has affine stabilizers and separated diagonal \cite[Proposition~1.1.2]{_HalpernLeistner_Onthestructureofinstabilityinmodulitheory}.
It is fundamental in the study of stratifications, cohomology, derived categories, and enumerative geometry of moduli stacks \cite{bdinkp-cohomology-symmetric,intrinsic-dt-ii,semiorthogonal-decompositions-stacks,_HalpernLeistner_DerivedThetastratificationsandtheDequivalenceconjecture,_HalpernLeistner_Onthestructureofinstabilityinmodulitheory}.
Let $\cX_\alpha\subset \Grad(\cX)$ be a connected component. 
We assume that $\cX_\alpha$ is quasi-compact, which holds automatically under mild conditions on $\cX$ \cite[\S6.2.2]{bhlink-component-lattice}. 
It is shown in \cite[Lemma~2.6.7]{IbanezNunez_stratificationsgoodmodulistacks} that $\cX_\alpha$ has a good moduli space $\pi_\alpha\colon \cX_\alpha\to X_\alpha$ and that the induced map $g_\alpha\colon X_\alpha\to X$ is affine,\footnote{While \cite[Lemma~2.6.7]{IbanezNunez_stratificationsgoodmodulistacks} assumes that $\cX$ has affine diagonal, the proof does not need it.} while both $X$ and $X_\alpha$ are finitely presented over $S$ by \cite[Theorem~6.1]{_Alper_Theetalelocalstructureofalgebraicstacks}.
The subject of this note is the following theorem, which is important, for instance, in the cohomological study of moduli stacks \cite{bdinkp-cohomology-symmetric}.
\end{para}

\begin{theorem}
    \label{thm-main}
The induced map $g_\alpha\colon X_\alpha\to X$ between good moduli spaces is finite.
\end{theorem}

Our argument also works under the assumption that $\cX$ is locally reductive and has an adequate moduli space, as we explain in \cref{adequate} below.

\begin{para}[Previous work]
\cref{thm-main} was known over an algebraically closed field for quotient stacks $\cX=(\Spec A)/G$ with $G$ reductive, by \textcite[Théorème]{luna-adherence} in characteristic $0$ and by \textcite{bate-geranios-martin-orbit-closures} in positive characteristic.
Thus, over an algebraically closed field of characteristic $0$, \cref{thm-main} follows by taking étale slices as in \textcite[Theorem~4.12]{_Alper_ALunaetaleslicetheoremforalgebraicstacks}.

Our proof is very different, simpler and works over any noetherian base. 
On the other hand \cite{luna-adherence,bate-geranios-martin-orbit-closures} show finiteness of $(\Spec A)^H\git \rZ_G(H) \to (\Spec A)\git G$ for any reductive subgroup $H$ of $G$ (in positive characteristic, $H$ has to be in addition $G$-completely reducible), while our proof treats the case $H\simeq \bG_{\mathrm{m}}^n$.
\end{para}

\begin{para}[Stacks of filtrations]
    \label{filtrations}
A crucial ingredient for us is the stack of filtrations $\Filt(\cX)$, defined as the mapping stack $\Filt(\cX)\coloneq\mathrm{Map}(\Theta,\cX)$, where $\Theta=\bA^1/\Gm$ is the quotient of $\bA^1$ by the usual scaling action of $\Gm$, see \textcite{_HalpernLeistner_Onthestructureofinstabilityinmodulitheory}. 
The associated graded map $\gr\colon \Filt(\cX)\to \Grad(\cX)$, defined by precomposition along $0\colon \BGm\to \Theta$, is quasi-compact and induces a bijection on connected components \cite[Lemma~1.3.8]{_HalpernLeistner_Onthestructureofinstabilityinmodulitheory}. 
Let $\cX_\alpha^+\subset \Filt(\cX)$ be the connected component mapping to $\cX_\alpha$, and denote $\gr_\alpha \colon \cX_\alpha^+\to \cX_\alpha$ the restriction of $\gr$.

Since $\cX$ has a good moduli space, it is \emph{$\Theta$-complete}, that is, the evaluation map $\ev\colon \Filt(\cX)\to \cX$, obtained by precomposing along $1\colon \Spec \bZ \to \Theta$, satisfies the valuative criterion for properness \cite[Proposition~3.21~(3)]{_Alper_Existenceofmodulispacesforalgebraicstacks}.
The evaluation map $\ev$ is representable by \cite[Proposition~1.1.13]{_HalpernLeistner_Onthestructureofinstabilityinmodulitheory}. 
Since $\cX_\alpha^+$ is quasi-compact, the restriction $\ev_\alpha\colon \cX_\alpha^+\to \cX$ of $\ev$ is proper.
\end{para}

The proof of \cref{thm-main} is based on a proposition and a lemma.
They are of independent interest, so we state them in their natural generality. 
They concern $\Theta$-action retracts and categorical moduli spaces. 

\begin{para}
A \emph{$\Theta$-action retract} \cite[\S5.1.10]{bhlink-component-lattice} is a prestack\footnote{By \emph{prestack} we mean a presheaf of groupoids on affine schemes. 
In \cite[\S5.1.10]{bhlink-component-lattice} $\cY$ was assumed to be an algebraic stack, which implies that $\cZ$ is one too \cite[\S5.1.11]{bhlink-component-lattice}, but the definition does not need this.} $\cY$ endowed with an action of the multiplicative monoid $\Theta$, together with the retraction $\cY\to \cZ$ that splits the idempotent morphism $\cY\xrightarrow{0} \cY$ given by multiplication by $0\in \Theta$.

For an example, take a stack of the form $\cY=U/\Gm$, where $U$ is a smooth affine complex $\Gm$-variety such that $\lim_{t\to 0} t\cdot x$ exists for all $x\in U(\bC)$, and let $\cZ=U^\Gm/\Gm$.
The $\Gm$-action on $U$ extends to an $\bA^1$-action and, passing to quotients, to a $\Theta$-action on $\cY$.
The retraction $\cY\to \cZ$ sends $x\mapsto \lim_{t\to 0} t\cdot x$.

For another example take $\cY=\Filt(\cX)=\Map(\Theta,\cX)$ with its natural $\Theta$-action and retraction $\gr\colon \cY=\Filt(\cX)\to\cZ=\Grad(\cX)$.
The $\Theta$-action restricts to $\cX^+_\alpha\subset \Filt(\cX)$, making $\gr_\alpha\colon \cX^+_\alpha\to \cX_\alpha$ a $\Theta$-action retract too, which is our main case of interest.
\end{para}

\begin{para}
A \emph{categorical moduli space} for an algebraic stack $\cZ$ is a map $\cZ\to Z$ to an algebraic space $Z$ through which any other map from $\cZ$ to an algebraic space factors uniquely.
Good moduli spaces are categorical by \cite[Theorem~3.12]{_Alper_Theetalelocalstructureofalgebraicstacks}.
\end{para}

\begin{proposition}
    \label{prop-categorical-moduli-space}
    Let $\cY\to \cZ$ be a $\Theta$-action retract, where $\cY$ and $\cZ$ are prestacks.
    Then, for any algebraic space $W$, precomposition along $\cY\to \cZ$ induces a bijection $\Hom(\cZ,W)\simeq \Hom(\cY,W)$. 
    
    In particular, if $\cY$ and $\cZ$ are algebraic stacks and $\cZ$ has a categorical moduli space $\cZ\to Z$, then the composition $\cY\to \cZ\to Z$ is also a categorical moduli space.
\end{proposition}

\begin{lemma}
    \label{lemma}
    Let $\cY$ be an algebraic stack and let $h\colon \cY\to Z$ be a quasi-compact quasi-separated categorical moduli space. Then $h_*\cO_\cY=\cO_Z$.\footnote{Here, and similarly in the rest of the note, $h_*\cO_\cY$ denotes the underived pushforward.}
\end{lemma}

Now we explain how the theorem follows from the proposition and the lemma.

\begin{proof}[Proof of \cref{thm-main}]
First, we note the commutativity of the diagram
\[\begin{tikzcd}[ampersand replacement=\&]
	\& {\cX_\alpha^+} \\
	{\cX_\alpha} \&\& \cX \\
	{X_\alpha} \&\& X.
	\arrow["{\mathrm{gr}_\alpha}"', from=1-2, to=2-1]
	\arrow["{\mathrm{ev}_\alpha}", from=1-2, to=2-3]
	\arrow["{\pi_\alpha}"', from=2-1, to=3-1]
	\arrow["{\pi\circ\mathrm{tot}_\alpha}", from=2-1, to=3-3]
	\arrow["\pi", from=2-3, to=3-3]
	\arrow["{g_\alpha}"', from=3-1, to=3-3]
\end{tikzcd}\]
where $\tot_\alpha\colon \cX_\alpha\to \cX$ is the obvious map.
Indeed, commutativity of the lower part of the diagram is immediate from the definition of $g_\alpha$, while the upper part of the diagram commutes by \cite[Lemma~2.2.2]{IbanezNunez_stratificationsgoodmodulistacks}. We know from \cite[Lemma~2.6.7]{IbanezNunez_stratificationsgoodmodulistacks} that $g_\alpha$ is affine, so we need to show that $g_{\alpha,*}(\cO_{X_\alpha})$ is coherent. 
By \cref{prop-categorical-moduli-space}, $\pi_\alpha\circ \gr_\alpha\colon\cX_\alpha^+\to X_\alpha$ is a categorical moduli space, so by \cref{lemma} we have $\pi_{\alpha,*}\gr_{\alpha,*}\cO_{\cX_\alpha^+}=\cO_{X_\alpha}$.
Thus
\[g_{\alpha,*}(\cO_{X_\alpha})=g_{\alpha,*}\pi_{\alpha,*}\gr_{\alpha,*}(\cO_{\cX_\alpha^+})=\pi_*\mathrm{ev}_{\alpha,*}(\cO_{\cX_\alpha^+}).\]
Now $\ev_\alpha$ is proper and representable, and thus $\mathrm{ev}_{\alpha,*}(\cO_{\cX_\alpha^+})$ is coherent, while $\pi_*$ preserves coherence by \textcite[Theorem~4.16, (x)]{_Alper_GoodmodulispacesforArtinstacks}. We conclude.
\end{proof}

\begin{para}
    The categorical moduli space $\cX_\alpha^+\to X_\alpha$ is an example of a \emph{non-reductive moduli space} in the sense of forthcoming work of David Rydh.
\end{para}

We proceed to show the proposition and the lemma.

\begin{proof}[Proof of \cref{prop-categorical-moduli-space}]
    The action $\Theta\times \cY\to \cY$ classifies a map $\cY\to \Filt(\cY)$ which is $\Theta$-equivariant for formal reasons.\footnote{The reader who prefers not to think about coherent equivariance will note that all we need are $\Theta$-actions and $\Theta$-equivariance in the weak sense, that is, considered in the homotopy category of prestacks.}
    Taking retracts of the multiplication by $0$ idempotents on $\cY$ and $\Filt(\cY)$, we obtain a map $\cZ\to \Grad(\cY)$ compatible with $\cY\to \Filt(\cY)$.

    For an algebraic space $W$, we have $\Filt(W)\simeq \Grad(W)\simeq W$ canonically because $\Theta\to \Spec \bZ$ and $\BGm \to \Spec \bZ$ are good moduli spaces.
    Given a map $f\colon \cY\to W$, applying $\Filt$ and $\Grad$ we obtain a diagram
\[\begin{tikzcd}[ampersand replacement=\&, row sep=scriptsize]
        \& {\cY} \& W \\
        {\cY} \& {\Filt(\cY)} \& {\Filt(W)} \\
        {\cZ} \& {\Grad(\cY)} \& {\Grad(W).}
        \arrow["f", from=1-2, to=1-3]
        \arrow["{\mathrm{id}}", no head, from=2-1, to=1-2]
        \arrow[ from=2-1, to=2-2]
        \arrow["{r}"', from=2-1, to=3-1]
        \arrow["{\mathrm{ev}}", from=2-2, to=1-2]
        \arrow[from=2-2, to=2-3]
        \arrow["{\mathrm{gr}}"', from=2-2, to=3-2]
        \arrow["\simeq"', from=2-3, to=1-3]
        \arrow["\simeq", from=2-3, to=3-3]
        \arrow[ from=3-1, to=3-2]
        \arrow[from=3-2, to=3-3]
    \end{tikzcd}\]
    This shows that $f$ factors through $r$.
    It does so uniquely because $r$ has a section. \qedhere
\end{proof}

\begin{para}[A reformulation]
\label{alternative-proof-proposition}
The proof of \cref{prop-categorical-moduli-space} can be rephrased as follows.
The two compositions $\Theta\times \cY \xrightarrow{\text{action}}\cY\xrightarrow{f}W$ and $\Theta\times \cY \xrightarrow{\text{projection}}\cY\xrightarrow{f}W$ agree because they do on $\{1\}\times \cY\subset \Theta\times \cY$ and $\Filt(W)\simeq W$.
Precomposing with $\cY\xrightarrow{0}\Theta\times \cY$ and $\cY\xrightarrow{1}\Theta\times \cY$ one deduces that $\cY\xrightarrow{f} W$ and $\cY\xrightarrow{0}\cY\xrightarrow{f} W$ agree. 
The result follows because $\cY\xrightarrow{0}\cY$ factors through $r$. 
Here, the diagrammatics are expressed directly instead of through $\Filt(\cY)$ and $\Grad(\cY)$.
\end{para}

\begin{proof}[Proof of \cref{lemma}]
    Let $R=\Spec_{\cO_{Z}}(h_*\cO_{\cY})$ and denote $a\colon R\to Z$ the obvious map. The map $\cY\to R$ factors uniquely through $h$ by the hypothesis, giving a map $u\colon Z\to R$. 
    We have a commutative diagram
\[\begin{tikzcd}[ampersand replacement=\&,row sep=scriptsize,column sep=scriptsize]
	\& {Z} \\
	{\cY} \&\& R \\
	\& {Z}
	\arrow["u", from=1-2, to=2-3]
	\arrow["{\mathrm{id}}"{description, pos=0.3}, from=1-2, to=3-2]
	\arrow["{h}", from=2-1, to=1-2]
	\arrow[from=2-1, to=2-3]
	\arrow["{h}"', from=2-1, to=3-2]
	\arrow["a", from=2-3, to=3-2]
\end{tikzcd}\]
    Applying affinization over $Z$, we obtain a new commutative diagram
\[\begin{tikzcd}[ampersand replacement=\&,row sep=scriptsize,column sep=scriptsize]
	\& {Z} \\
	R \&\& R \\
	\& {Z}
	\arrow["u", from=1-2, to=2-3]
	\arrow["{\mathrm{id}}"{description, pos=0.3}, from=1-2, to=3-2]
	\arrow["a", from=2-1, to=1-2]
	\arrow["{\mathrm{id}}"{description, pos=0.2}, from=2-1, to=2-3]
	\arrow["a"', from=2-1, to=3-2]
	\arrow["a", from=2-3, to=3-2]
\end{tikzcd}\]
    that shows that $u$ and $a$ are inverses of each other. 
    The result follows.
\end{proof}

\begin{para}[Extension to \texorpdfstring{$\Grad^n$}{Grad\textasciicircum n}]
Suppose that $\cX$ has quasi-compact graded points \cite[\S6.2.2]{bhlink-component-lattice}.
Then any connected component $\cX_\alpha\subset\Grad^n(\cX)$ for any $n\in \bN$ has a good moduli space that is finite over $X$.
This follows by either a repeated application of \cref{thm-main} or because $\cX_\alpha$ is isomorphic to a component of $\Grad(\cX)$ compatibly with maps to $\cX$, by \cite[Theorem~6.2.3]{bhlink-component-lattice}.
\end{para}

\begin{para}[Adequate moduli space case]
    \label{adequate}
    Suppose that $\cX$ has an adequate moduli space $\pi\colon \cX\to X$ in the sense of \cite{_Alper_Adequatemodulispacesandgeometricallyreductivegroupschemes}.
    This is a weakening of the notion of good moduli space useful in positive and mixed characteristic.
    Then the conclusion of \cref{thm-main} holds too so long as we assume that $\cX$ is locally reductive in the sense of \textcite[Definition~2.5]{_Alper_Existenceofmodulispacesforalgebraicstacks}, meaning that $\cX$ has an étale stabilizer-preserving cover by a quotient stack $\Spec(A)/\mathrm{GL}_n$.

    In that case, the proof of \cite[Lemma~2.6.7]{IbanezNunez_stratificationsgoodmodulistacks} shows that $\cX_\alpha$ has an adequate moduli space $\pi_\alpha\colon \cX_\alpha\to X_\alpha$ that is affine over $X$, and $\ev_\alpha\colon \cX_\alpha^+\to \cX$ is proper by \cite[Proposition~3.21~(3)]{_Alper_Existenceofmodulispacesforalgebraicstacks} as explained in \cref{filtrations}.
    Adequate moduli spaces are categorical moduli spaces by \cite[Theorem~3.12]{_Alper_Theetalelocalstructureofalgebraicstacks}.
    The pushforward $\pi_*$ preserves coherence \cite[Theorem~6.3.3]{_Alper_Adequatemodulispacesandgeometricallyreductivegroupschemes}.
    Thus our argument shows that $X_\alpha\to X$ is finite.
\end{para}

\begin{para*}[Acknowledgements]
    I would like to thank Andres Fernandez Herrero and Tasuki Kinjo for helpful discussions.
\end{para*}

\begin{para*}[AI statement]
    The mathematics of this note were completed in March 2025 without the use of AI.
    In the present version, we used AI to review the manuscript.
    It found typos, the reference \cite{bate-geranios-martin-orbit-closures}, and the reformulation \cref{alternative-proof-proposition}, thanks to which we realised that our proof of \cref{prop-categorical-moduli-space} does not need the map $\cY\to \Filt(\cY)$ classifying the $\Theta$-action to be a closed and open immersion, which we previously used.
    The text of this paper was entirely written by the author.
\end{para*}

%\printendnotes

%\clearpage
\printbibliography

\authorinforule

\authorinfo[andresibaneznunez.com]{Andrés Ibáñez Núñez}
    {andres.ibaneznunez@ed.ac.uk}
    {School of Mathematics, University of Edinburgh, United Kingdom}
    
\end{document}